\documentclass[preprint,12pt]{elsarticle}
\usepackage{lineno,hyperref}
 
\modulolinenumbers[5]
\journal{}
\usepackage{amsfonts}
\usepackage{amsmath}
\usepackage{amssymb}
\usepackage{amsthm}
\usepackage{epstopdf}
\usepackage{lscape}
\usepackage{subfig}
\usepackage{multirow}
\usepackage{adjustbox}
\usepackage{rotating}
\usepackage{amsfonts}
\usepackage{xcolor}
\usepackage{soul}
\usepackage{comment}

\biboptions{sort&compress}

\newtheorem{Theorem}{Theorem}[section]
\newtheorem{lemma}[Theorem]{Lemma}

\newtheorem{conjecture}[Theorem]{Conjecture}
\newtheorem{corollary}[Theorem]{Corollary}

\usepackage[left=1in, right=1in, top=0.8in, bottom=1in]{geometry}
\usepackage{graphicx}
\usepackage{epigraph}
\numberwithin{equation}{section}

\usepackage{array}
\usepackage{float}
\usepackage{setspace}

\makeatletter
\let\c@algorithm\c@theorem

\makeatother
\makeatletter
\gdef\emailauthor#1#2{\stepcounter{ead}%
  \g@addto@macro\@elseads{\raggedright%
    \let\corref\@gobble \eadsep\texttt{#1}\def\eadsep{\unskip,\space}}%
}
\makeatother

\makeatletter
\def\ps@pprintTitle{%
  \let\@oddhead\@empty
  \let\@evenhead\@empty
  \let\@oddfoot\@empty
  \let\@evenfoot\@empty
}
\makeatother

\begin{document}\singlespacing
\begin{frontmatter}
\title{A Note on Adjacent Vertex Distinguishing Total Colorings of Direct and Skew Products of Graphs}
\author{Vandita Narayan Kamat\textsuperscript{*} and Srinivasa Rao Kola}

\ead{kamatvandita3@gmail.com}
\ead{srinukola@nitk.edu.in}
\cortext[*]{Corresponding author}
\address{Department of Mathematical and Computational Sciences,
\\National Institute of Technology Karnataka, Surathkal, Karnataka, India--575025}

		\begin{abstract}
        The total chromatic number and the Adjacent Vertex Distinguishing (AVD) total chromatic number of a graph $G$ are denoted by $\chi''(G)$ and $\chi''_a(G)$, respectively. In this paper, for the direct product $G\times H$ of any two graphs $G$ and $H$, we give an upper bound for $\chi''(G\times H)$ and an improved upper bound for $\chi''_a(G\times H)$ using a total or an AVD-total coloring of $G$ or $H$, respectively. Also, we improve the above upper bounds for $\chi''(K_m\times C_r)$, $\chi''_a(K_m\times K_n)$ and $\chi''_a(K_m\times C_r)$ where $m$ and $n$ are distinct odd primes, and $r$ is an odd integer relatively prime to $m$. Further, we determine the AVD-total chromatic number $C_m\times H$, where $H$ is any $r$-regular graph with $r\le m-1$. Moreover, for the skew product $G\mathbb{\triangle} H$ of any two graphs $G$ and $H$, we establish upper bounds for $\chi''(G\mathbb{\triangle} H)$ and $\chi''_a(G\mathbb{\triangle} H)$. As part of applications, we obtain exact values and upper bounds for the total and AVD-total chromatic numbers of direct and skew products of some classes of graphs.

    \end{abstract}
		
	\end{frontmatter}
    
\section{Introduction}
\noindent For a  graph $G$ and some $c \in \mathbb{N}$, a $c$-total coloring $f$ of $G$ is a mapping from $V(G) \cup E(G) $ to $\{1,2,\ldots,c\}$ such that \begin{enumerate}
    \item[(i)] for any two adjacent vertices $u$ and $v$, $f(u)\neq f(v)$,
    \item[(ii)] for any two adjacent edges $uv$ and $uw$, $f(uv)\neq f(uw)$ and
    \item[(iii)] for any edge $uv$, $f(uv)\neq f(u)$ and $f(uv)\neq f(v)$.
\end{enumerate}
The minimum integer $c$ for which $G$ admits a $c$-total coloring is called the total chromatic number of $G$, denoted by $\chi''(G)$. It is clear that $\Delta(G)+1$ is a lower bound for $\chi''(G)$. Behzad \textnormal{\cite{behzad1965graphs, behzad1969total}} and Vizing \textnormal{\cite{vizing1964estimate}} independently formulated the total coloring conjecture as follows.
\begin{conjecture}[\textnormal{\cite{behzad1965graphs, behzad1969total,vizing1964estimate}}] \label{c1} 
   For a simple graph $G$, $\chi''(G) \le \Delta(G)+2$,
 where $\Delta(G)$ is the maximum degree of $G$. 
\end{conjecture} 

In 2005, Zhang \textit{et al}. \cite{avdzhang} introduced the notion of Adjacent Vertex Distinguishing total coloring (AVD-total coloring) of a graph. A total coloring $f$ of $G$ is called an AVD-total coloring, if for every pair of adjacent vertices $u$ and $v$, we have $C_f(u)\neq C_f(v)$. Here, for any vertex $w \in V(G)$, $C_f(w)$ or $C(w)$ is its color set, defined as
$C_f(w)=\{f(w)\}\cup \{f(wy): wy\in E(G)\}.$ The minimum number of colors used in an AVD-total coloring of $G$ is called the AVD-total chromatic number $\chi_a''(G)$ of $G$. In 2005, Zhang \textit{et al}.  \cite{avdzhang} conjectured the following.
\begin{conjecture}\textnormal{\cite{avdzhang}}\label{c2}
    For a simple connected graph $G$ of order at least $2$,
$\chi_a''(G)\le \Delta(G)+3.$

\end{conjecture} 
\begin{Theorem} \textnormal{\cite{avdzhang}}\label{max} If a graph $G$ has two adjacent vertices of maximum degree, then $\chi_a''(G) \ge \Delta(G)+2$.
\end{Theorem}
\begin{Theorem}\textnormal{\cite{konig}} \label{konig} König's theorem: If $G$ is a bipartite graph, then $\chi'(G)=\Delta(G)$.
\end{Theorem}
\section{AVD-total Colorings of Direct Products of Graphs}

\begin{lemma} \label{l1}Let $G$ and $H$ be two graphs with $V(G)=\{v_1,v_2,\ldots, v_n\}$ and $V(H)=\{u_1,u_2,\ldots,u_m\}$. For any edge $v_iv_k\in E(G)$, the subgraph $H^{(i,k)}$ of $G\times H$ induced by $\{(v_i,u_j) :j=1,2,\dots,m\}$ and $\{(v_k,u_j) :j=1,2,\dots,m\}$ is isomorphic to $ K_2 \times H$.
\end{lemma}

\begin{lemma}\label{cover}
Every graph $H$ having at least one edge, has a subgraph $F$ in which every component is an edge or a
cycle, and which contains every vertex of degree $\Delta(H)$.
\end{lemma}

\begin{Theorem}\label{newcompactavd1}
Let $G$ be a graph with $\chi'(G)=\Delta(G)$, $\chi''_a(G) \le \Delta(G)+c$ for some $c \in \mathbb{N}$. Then, for any graph $H$, $\chi''_a(G\times H)\le \Delta(G\times H)+c$.
\end{Theorem}

\begin{proof}

Let $V(G)=\{v_1,v_2,\ldots,v_n\}$ and $V(H)=\{u_1,u_2,\ldots,u_m\}$. Since $\chi'(G)=\Delta(G)$, $E(G)$ can be partitioned into matchings $A_1,A_2,\ldots,A_{\Delta(G)}$. For any edge $v_iv_k\in E(G)$, by Lemma \ref{l1}, the subgraph $H^{(i,k)}$ of $G\times H$ induced by $\{(v_i,u_j) :j=1,2,\dots,m\}$ and $\{(v_k,u_j) :j=1,2,\dots,m\}$ is isomorphic to $K_2 \times H$. Let $F$ be as discussed in Lemma \ref{cover}. For a cycle $u_1u_2\cdots u_su_1$ in $F$, we add the $s$ edges $
          (v_i,u_1)(v_k,u_2),\ (v_i,u_2)(v_k,u_3), \ldots,\\
         (v_i,u_{s-1})(v_k,u_s),\ (v_i,u_s)(v_k,u_1)
        $ to $B_1^{(i,k)}$, and for the edge $ u_lu_r$ in $F$, we add the edges $
          (v_i,u_l)(v_k,u_r)$ and $(v_i,u_r)(v_k,u_l)$ to $B_1^{(i,k)}$, to make it a matching of $H^{(i,k)}$ containing every maximum degree vertex of $H^{(i,k)}$. 

Now, $H^{(i,k)}-B_1^{(i,k)}$ is a bipartite graph with maximum degree $\Delta(H)-1$.  Hence, by Theorem \ref{konig}, the edge set of $H^{(i,k)}-B_1^{(i,k)}$ can be partitioned into $\Delta(H)-1$ matchings $B_2^{(i,k)},B_3^{(i,k)},\ldots,B_{\Delta(H)}^{(i,k)}$. Let $f:V(G) \cup E(G) \rightarrow \{1,2,\ldots, \Delta(G)+c\}$  be a  $(\Delta(G)+c)$-AVD-total coloring of $G$. Now, we define a map $g:V(G\times H) \cup E(G \times H) \rightarrow \{1,2,\ldots, \Delta(G)\Delta(H)+c\}$ as follows.
\begin{enumerate}
    \item[(i)] For each $i=1,2,\ldots,n$, $g((v_i,u_j))=f(v_i)$ for all $j=1,2,\ldots,m$.
    \item[(ii)] For every $v_iv_k \in E(G)$,
     $g(e)=f(v_iv_k)$ for all $e \in B_1^{(i,k)}$.
    \item[(iii)] For each $v_iv_k \in A_p$, $p=1,2,\ldots, \Delta(G)$, $g(e)=\Delta(G)+c+(t-1)+(p-1)[\Delta(H)-1]$, for all $e \in B_t^{(i,k)}$, $t=2,3,\ldots, \Delta(H)$.
\end{enumerate}
Let $(v_i,u_j)(v_k,u_l)\in E(G\times H)$ with $\deg(v_i,u_j)=\deg(v_k,u_l)$.
\\\textbf{Case 1: } When $(v_i,u_j)$ is saturated by some $B_1^{(i,r)}$, for some $v_iv_r\in E(G)$, $(v_i,u_j)$ is saturated by $B_1^{(i,t)}$, for every edge $v_iv_t\in E(G)$. Thus, $C_f(v_i) \subseteq C_g((v_i,u_j)) \subseteq C_f(v_i) \cup \{\Delta(G)+c+1,\Delta(G)+c+2,\ldots,\Delta(G) \Delta(H) +c\}$ and similarly, $C_f(v_k) \subseteq C_g((v_k,u_l)) \subseteq C_f(v_k) \cup \{\Delta(G)+c+1,\Delta(G)+c+2,\ldots,\Delta(G) \Delta(H) +c\}$. Since $C_f(v_i) \neq C_f(v_k)$, $C_g((v_i,u_j)) \neq C_g((v_k,u_l))$.
\\\textbf{Case 2: } When $(v_i,u_j)$ is not saturated by some $B_1^{(i,r)}$, for some edge $v_iv_r\in E(G)$, $(v_i,u_j)$ is not saturated by $B_1^{(i,t)}$, for every edge $v_iv_t\in E(G)$. Here, $\{f(v_i)\} \subseteq C_g((v_i,u_j)) \subseteq \{f(v_i)\} \cup \{\Delta(G)+c+1,\Delta(G)+c+2,\ldots,\Delta(G) \Delta(H) +c\}$. Since $f(v_k) \in C_g((v_k,u_l))$ and $f(v_k)\notin C_g((v_i,u_j))$, we get $C_g((v_i,u_j)) \neq C_g((v_k,u_l))$.
Hence $g$ is an AVD-total coloring of $G\times H$ using $\Delta(G) \Delta(H) +c$ colors. \qedhere

\end{proof}

 \begin{corollary} If $G$ is any graph such that $\chi''_a(G)=\Delta(G)+1$, then, for any graph $H$, $ \chi''_a(G \times H)= \Delta(G\times H)+1$.
\end{corollary}
\begin{Theorem}\label{newcompacttotal1}
Let $G$ be a graph with $\chi'(G)=\Delta(G)$, $\chi''(G) \le \Delta(G)+c$ for some $c \in \mathbb{N}$. Then, for any graph $H$, $\chi''(G\times H)\le \Delta(G\times H)+c$.
\end{Theorem}
\begin{proof}
   Follows from Theorem \ref{newcompactavd1}.
\end{proof}
\begin{Theorem} If $G$ is any graph with $\chi'(G)=\Delta(G)$ and $\chi''(G)=\Delta(G)+1$, then, for any graph $H$, $ \chi''(G \times H)= \Delta(G\times H)+1$.
\end{Theorem}

\begin{corollary} If $G$ is any graph with $\chi''_a(G)=\Delta(G)+1$, then, for any graph $H$, $ \chi''(G \times H)= \Delta(G\times H)+1$.
\end{corollary}

\begin{Theorem}\label{avdtotalthm2}
Let $G$ be a graph such that  $\chi'(G)=\Delta(G)$. Then, for any graph $H$ with $\chi''_a(H) \le \Delta(H)+c$, for some $c \in \mathbb{N}$, $ \chi''_a(G\times H)\le \Delta(G\times H)+c$.
\end{Theorem}
\begin{proof}
    
   Let $V(G)=\{v_1,v_2,\ldots,v_n\}$ and $V(H)=\{u_1,u_2,\ldots,u_m\}$. The matchings $A_1,A_2,\ldots,\\ A_{\Delta(G)}$ of $E(G)$ and the matchings $B_1^{(i,k)},B_2^{(i,k)},\ldots,B_{\Delta(H)}^{(i,k)}$ of $E(H^{(i,k)})$ are as described in the proof of Theorem \ref{newcompactavd1}. Let $f:V(H) \cup E(H) \rightarrow \{1,2,\ldots, \Delta(H)+c\}$  be a  $(\Delta(H)+c)$-AVD-total coloring of $H$. We define a total coloring map of $G\times H$, $g:V(G\times H) \cup E(G \times H) \rightarrow \{1,2,\ldots, \Delta(G)\Delta(H)+c\}$ as follows.
\begin{enumerate}
    \item[(i)]For each $j=1,2,\ldots,m$, $g((v_i,u_j))=f(u_j)$ for all $i=1,2,\ldots,n$.
    \item[(ii)] For every edge $v_iv_k\in A_1$, $g((v_i,u_j)(v_k,u_l))= g((v_k,u_j)(v_i,u_l))= f(u_ju_l)$, for all $u_ju_l \in E(H)$.
    \item[(iii)] For every edge $v_iv_k \in A_p$, $2\le p\le \Delta(G)$, 
    $g(e)=\Delta(H)+c+t+(p-2)\Delta(H)$, for all $e \in B_t^{(i,k)}$, $t=1,2,\ldots, \Delta(H)$.
\end{enumerate}
Hence using an argument similar to that in Theorem \ref{newcompactavd1}, $g$ is an AVD-total coloring of $G\times H$ using $\Delta(G) \Delta(H) +c$ colors.
\end{proof}

\begin{corollary}
    Let $G$ be a graph such that  $\chi''_a(G)=\Delta(G)+1$. Then, for any graph $H$ with $\chi''_a(H) = \Delta(H)+1$, $ \chi''_a(G\times H)= \Delta(G\times H)+1$.

\end{corollary}

\begin{Theorem}\label{newcompacttotal2}
    Let $G$ be a graph such that  $\chi'(G)=\Delta(G)$. Then, for any graph $H$ with $\chi''(H) \le \Delta(H)+k$, for some $c \in \mathbb{N}$, $ \chi''(G\times H)\le \Delta(G\times H)+k$.
\end{Theorem}
 We improve the existing bound for the AVD-total chromatic number of the direct product of two graphs $G$ and $H$. \begin{Theorem}\label{indirect}
    For graphs $G$ and $H$, $\chi''_a(G\times H)\le \min \{\chi''_a(G)+\chi'(G)(\Delta(H)-1),\chi''_a(H)+\chi'(H)(\Delta(G)-1), \chi''_a(G)+(\chi'(H)-1)\Delta(G),\chi''_a(H)+(\chi'(G)-1)\Delta(H)\}$.
\end{Theorem}\begin{proof} The proof can be achieved by extending Theorem \ref{newcompactavd1} and Theorem  \ref{avdtotalthm2}. \qedhere

\end{proof}

\begin{Theorem}
    For graphs $G$ and $H$, $\chi''(G\times H)\le \min \{\chi''(G)+(\chi'(H)-1)\Delta(G),\chi''(H)+(\chi'(G)-1)\Delta(H),\chi''(G)+\chi'(G)(\Delta(H)-1),\chi''(H)+\chi'(H)(\Delta(G)-1)\}$.
\end{Theorem}
\begin{Theorem}\label{prodcycle}
For any odd integer $m\ge3$ and any $r$-regular graph $H$ such that $m\ge r+1$,  $\chi''_a(C_m \times H)=\Delta(C_m\times H)+2=2r+2$.
\end{Theorem}
\begin{proof}
\noindent Let $C_m:v_1v_2\ldots v_mv_1$ and $V(H)=\{u_1,u_2,\ldots ,u_n\}$. The graph $C_m\times H$ is $2r$-regular graph, hence by using Theorem \ref{max}, $\chi''_a(C_m \times H)\ge \Delta(C_m\times H)+2=2r+2$. From Lemma $2.1$, for $v_iv_k\in E(C_m)$, the subgraph of $C_m\times H$ induced by $\{(v_i,u_j) :j=1,2,\dots,n\}$ and $\{(v_k,u_j) :j=1,2,\dots,n\}$ is isomorphic to $K_2 \times H$ and edges can be partitioned into $r$ perfect matchings $B_1^{(i,k)},B_2^{(i,k)},\ldots, B_{r}^{(i,k)}$. 

Now, we represent the graph $C_m\times H$ using a multigraph $G$. The vertex set of $G$, $V(G)=\{V_1,V_2,\ldots,V_m\}$, where $V_i=\{(v_i,u_j):j=1,2,\ldots,n\}$ for $1\le i\le m$ is an independent set. If $v_iv_{i+1}\in E(C_m)$,  then $V_i$ and $V_{i+1}$ are adjacent with $r$ edges $e_1^{(i,i+1)},e_2^{(i,i+1)},\ldots, e_{r}^{(i,i+1)}$ representing $B_1^{(i,i+1)},B_2^{(i,i+1)},\ldots, B_{r}^{(i,i+1)}$ respectively. Now, we define an AVD-total coloring $f: V(G) \cup E(G) \to \{ 1,2,\ldots,2r+2\}$ in Table \ref{table1} when $r$ is even and Table \ref{table2} when $r$ is odd.

\begin{table}[H]
\centering
\begin{tabular}{|l|c|c|c|}
\hline
$i$ & $f(V_i)$ & $f(e_1^{(i,i+1)}),f(e_2^{(i,i+1)}),\ldots,f(e_r^{(i,i+1)})$ & $\overline{C_f}(V_i)$\\ \hline
$i=1$ & $2r+1$ & $1,2,\ldots,r$ & $2r+2$\\
$i=2$ & $r+1$ & $r+3,r+4,\ldots,2r+2$ & $r+2$\\
$4\le i\le r$, $i$ even & $r+i-1$ & $r+i+1,r+i+2,\ldots,2r+2,1,2,\ldots,i-2$ & $r+i$\\
$3\le i\le r+1$, $i$ odd & $i-2$ & $i,i+1,\ldots,i+r-1$ & $i-1$\\
$r+2\le i\le m-1$, $i$ even & $2r+1$ & $1,2,\ldots,r$ & $2r+2$\\
$r+3\le i\le m$, $i$ odd & $2r+2$ & $r+1,r+2,\ldots,2r$ & $2r+1$\\
\hline
\end{tabular}
\caption{AVD-total coloring $f$ of $G$ using $2r+2$ colors, when $r$ is even .}\label{table1}
\end{table}

\begin{table}[H]
\centering
\begin{tabular}{|l|c|c|c|}
\hline
$i$ & $f(V_i)$ & $f(e_1^{(i,i+1)}),f(e_2^{(i,i+1)}),\ldots,f(e_r^{(i,i+1)})$ & $\overline{C_f}(V_i)$\\ \hline
$i=1$ & $2r+2$ & $1,2,\ldots,r$ & $r+1$ \\

$i=2$ & $r+1$ & $r+3,r+4,\ldots,2r+2$ & $r+2$\\

$4\le i\le r+1$, $i$ even & $r+i-1$ & $r+i+1,r+i+2,\ldots,2r+2,1,\ldots,i-2$ & $r+i$\\

$3\le i\le r$, $i$ odd & $i-2$ & $i,i+1,\ldots,i+r-1$ & $i-1$\\
$i=r+2$ & $r+1$ & $r+2,r+3,\ldots,2r+1$ & $r$\\
$r+3\le i\le m-1$, $i$ even & $2r+2$ & $1,2,\ldots,r$ & $r+1$\\
$r+4\le i\le m$, $i$ odd & $r+1$ & $r+2,r+3,\ldots,2r+1$ & $2r+2$\\
\hline
\end{tabular}
\caption{AVD-total coloring $f$ of $G$ using $2r+2$ colors, when $r$ is odd .}\label{table2}
\end{table}
 As any vertex $(v_i,u_j)\in C_m\times H$ receives all the colors from $C_f(V_i)$, hence $f$ is an AVD-total coloring of $C_m \times H$ for odd integers $m\ge 3$ and $m\ge r+1$. \qedhere \end{proof}

\begin{corollary}
    For any odd integer $m\ge3$ and any integer $n\ge3$,  $\chi''_a(C_m \times C_n)=\Delta(C_m\times C_n)+2=6$.
\end{corollary}
\begin{corollary}
    For any odd integer $m\ge3$ and any $r$-regular graph $H$ such that $m\ge r+1$,  $\chi''(C_m \times H)\le \Delta(C_m\times H)+2=2r+2$.
\end{corollary}

D. Castonguay \textit{et al}. \cite{CASTONGUAY2021306} used the concept of Hamiltonian decomposition of the graph $K_m \times K_n$ using Hamiltonian cycle decomposition of $K_m$ and $K_n$ to prove that for odd numbers $m\ge 5$, $n \ge 5$, $\chi''(K_m \times K_n)=\Delta(K_m \times K_n) + 1$. We adopt an approach inspired by them.
\begin{Theorem}\label{kmkn}
    For any two distinct prime numbers $m, n \ge 5$, $\chi''_a(K_m \times K_n) \le \Delta(K_m \times K_n) + 3$.
\end{Theorem}
 \begin{proof}
    
Without loss of generality, let $m<n$. Let $V(K_m)=\{v_0,v_1, \ldots, v_{m-1}\}$ and those of $ V(K_n) =\{u_0,u_1, \ldots, u_{n-1} \}$. We use an alternate AVD-total coloring $f$ of $K_m$ when $m$ is odd such that for $k=1,2,\ldots,\frac{m-1}{2}$, every pair of vertices $v_{k}$ and
$v_{m-2-k}$ miss one same color in their respective color sets. Note that, in the cycle $C_i=(v_{0i},v_{1i},\ldots,v_{(m-1)i})$ of $K_m$, when $i$ is even, choose $k=\frac{i-2}{2}$ and when $i$ is odd, choose $k=\frac{m-i-2}{2}$, so that the vertices $v_{k}$ and
$v_{m-k-2}$ are adjacent in $C_i$. Thus, let the common color missed by
$v_{k}$ and
$v_{m-2-k}$
be denoted by $q_i$, for $i=1,2,\ldots,\tfrac{m-1}{2}$. Moreover, let $\overline{C_f}(v_j)=\{1,2,\ldots, m+2\} - C_f(v_j)$ and has a cardinality $2$ for each vertex $v_j$. The vertex $v_i$ and the edges of $K_m$ 
$
M_i =
\{
v_{(i-j)\bmod m}v_{(i+j) \bmod m}
:
j = 1,2,\ldots,\frac{m-1}{2}
\}$, where $i = 0,1,\ldots,m-1$ receive the color $i+1$. We recolor a few edges of $K_m$ as follows.

 \noindent \textbf{Case 1:} When $m=4p+1$, $p>1$
. \\ $f(v_{k}v_{m-2-k})=m+1$, for $k=0,2,\ldots,\frac{m-1}{2}-2$.$f(v_kv_{k+1})=m+2$, for $k=0,2,\ldots,\frac{m-1}{2}-4,\frac{m-1}{2}+1,\frac{m-1}{2}+3,\ldots,m-2 .$ $f(v_{m-1}v_\frac{m-1}{2})=m+1$.
\\ \noindent$\textbf{Case 2: } \text{When } m=4p+3$, $p\ge 1$. \\ $f(v_{k}v_{m-2-k})=m+1$, for $k=0,2,\ldots,\frac{m-1}{2}-1.$ $f(v_kv_{k+1})=m+2$, for $k=1,3,\ldots,\frac{m-1}{2}-2,\frac{m-1}{2}+1,\frac{m-1}{2}+3,\ldots,m-3$. $f(v_0v_{m-1})=m+2$.

We define a Hamiltonian cycle decomposition of 
$ K_m \times K_n $ as follows. For every $i=1,2,\ldots,\frac{m-1}{2}$ and $j=1,2,\ldots,n-1$ we define $C_i^{(j)}=\big(
(v_{0i},u_{0j}),
(v_{1i},u_{1j}), (v_{2i},u_{2j}),\ldots, \\(v_{(mn-1)i} ,u_{(mn-1)j}),(v_{0i},u_{0j}) \big)$, where the indices corresponding to the first coordinates are taken $\bmod \text{ }m$ and where the indices corresponding to the second coordinates are taken $\bmod \text{ }n$. We define a total coloring map $g:V(K_m \times K_n)\cup E(K_m \times K_n)\rightarrow \{1,2,\ldots,(m-1)(n-1)+3\}$ as follows. \begin{enumerate}
    \item[(i)] $g((v_i,u_j))=f(v_i)$ for all $j=0,1,\ldots, n-1$ and $i=0,1,\ldots, m-1$. \item[(ii)] For every $(v_{ri},u_{rj})(v_{ki},u_{kj})\in C_i^{(1)}$, $g((v_{ri},u_{rj})(v_{ki},u_{kj}))=f(v_{ri}v_{ki})$,
where $j=1,2,\ldots, \\ n-1$ and $i=1,\ldots, \frac{m-1}{2}$. At this stage for each vertex of the type $(v_i,u_j)$, $C_g((v_i,u_j))= C_f(v_i)$, for all $j=0,1,\ldots, n-1$ and $i=0,1,\ldots, m-1$. \item[(iii)] 
We start by taking cycle $C_i$ of $K_m$. In cycle $C_i$, the chosen pair of vertices $v_{k}$ and $v_{m-2-k}$ are adjacent. For each cycle $C_i^{(j)}$, $j=2,3,\ldots,n-1$, look at the first occurrence of the edge $(v_{k},u_{k_j})(v_{m-2-k},u_{l_j})$. Note that the $u_{k_j}$s and $u_{l_j}$s are unique to the cycle $C_i^{(j)}$.

Each $C_i^{(j)}$ is an odd cycle on $mn$ vertices and can be edge colored using two new colors $a_i^{(j)}$ and $b_i^{(j)}$ in alternate pattern starting from $(v_{m-2-k},u_{l_j})$, and by giving the edge $(v_{k},u_{k_j})(v_{m-2-k},u_{l_j})$ color $q_i$. Among all vertices of $K_m \times K_n$ only  $(v_{m-2-k},u_{l_j})$ misses color $b_i^{(j)}$ in its color set and only  $(v_{k},u_{k_j})$ misses color $a_i^{(j)}$ in its color set. Rest all the vertices will always have $a_i^{(j)}$ and $b_i^{(j)}$ both in their color sets. The vertices un-utilized in the selection of these $n-2$ vertices will retain the same missing colors as that of their first cordinate vertex in the AVD-total coloring $f$ of $K_m$. The vertices $\overline{C_g}(v_{m-1},u_j)=\overline{C_f}(v_{m-1})$, for $j=0,1,\ldots,n-1$. Here, $\{a_i^{(j)},b_i^{(j)}:j=1,2,\ldots,n-1\}=\{m+3,m+4,\ldots, (m-1)(n-1)+3\}$.
\end{enumerate}
Since we have used $m+2$ colors for $\frac{m-1}{2}$ cycles of $K_m \times K_n$ and then introduced two new colors for each remaining cycle, we end up using total $ m+2 + 2\times{[\frac{(m-1)(n-1)}{2}-\frac{m-1}{2}]}= (m-1)(n-1)+3$ colors .
\end{proof}
\begin{Theorem}

    For any odd prime integer $m$ odd integer $n\ge 3$ such that $\gcd(m,n) = 1$, $\chi''_a(K_m \times C_n) \le \Delta(K_m \times C_n) +3$.
\end{Theorem}
\begin{proof}
    Follows from Theorem \ref{kmkn}.
\end{proof}
\begin{Theorem}
    For any odd prime number $m \in \mathbb{N}$ and any odd $n \in \mathbb{N}$ such that $\gcd(m,n) = 1$, $\chi''(K_m \times C_n) \le \Delta(K_m \times C_n) +2$.
\end{Theorem}
\begin{proof}
    Follows from Theorem \ref{kmkn}.
\end{proof}
 \section{Results on Skew product and Converse skew product of Graphs}
\begin{Theorem}\label{avdskew}
Let $H$ be a graph with $\chi''_a(H) \le \Delta(H)+c$ for some $c \in \mathbb{N}$. If $\chi'(H)=\Delta(H)$ or for any graph $G$, $\chi'(G)=\Delta(G)$, then $\chi''_a(G\mathbb{\triangle} H)\le \Delta(G\mathbb{\triangle} H)+c$.
\end{Theorem}

\begin{proof}
Let $f:V(H) \cup E(H) \rightarrow \{1,2,\ldots, \Delta(H)+c\}$  be a  $(\Delta(H)+c)$-AVD-total coloring of $H$, and let $\chi'(G)=\Delta(G)$. Let the matchings $A_1,A_2,\ldots,A_{\Delta(G)}$ and $B_1^{(i,k)},B_2^{(i,k)},\ldots,B_{\Delta(H)}^{(i,k)}$ be as defined in Theorem \ref{newcompactavd1}. Now, we define a map $g:V(G\mathbb{\triangle} H) \cup E(G\mathbb{\triangle} H) \rightarrow \{1,2,\ldots, \Delta(G)\Delta(H)+\Delta(H)+c\}$ of $G\mathbb{\triangle} H$ as follows.
\begin{enumerate}
    \item[(i)] For each copy $H_{v_i}$ corresponding to $v_i\in V(G)$, we define $g=f$.
    \item[(ii)] For every edge $v_iv_k \in A_p$, $1\le p\le \Delta(G)$, 
    $g(e)=\Delta(H)+c+t+(p-1)(\Delta(H))$, for all $e \in B_t^{(i,k)}$, $t=1,2,\ldots, \Delta(H)$.
\end{enumerate}
For a vertex $(v_i,u_j)\in V(G\mathbb{\triangle} H)$, $C_f(u_j) \subseteq C_g((v_i,u_j)) \subseteq   C_f(u_j)\cup \{\Delta(H)+c+1,\Delta(H)+c+2,\ldots,\Delta(H) +c+\Delta(G) \Delta(H)\}$. Hence, the resulting coloring $g$ is an AVD-total coloring of $G\mathbb{\triangle} H$ using $\Delta(G\mathbb{\triangle} H)+c$ colors. For the case when $\chi'(H)=\Delta(H)$, $E(G\times H)$ can be colored in a similar fashion. 
\end{proof}

\begin{Theorem}\label{tskew}
Let $H$ be a graph with $\chi''(H) \le \Delta(H)+c$ for some $c \in \mathbb{N}$. If $\chi'(H)=\Delta(H)$, or, for any graph $G$, $\chi'(G)=\Delta(G)$,  then $\chi''(G\mathbb{\triangle} H)\le \Delta(G\mathbb{\triangle} H)+c$.
\end{Theorem}

\begin{Theorem} \label{ineqskew}
    For graphs $G$ and $H$, $\chi''_a(G\mathbb{\triangle}(H)\le \min\{\chi''_a(H)+\chi'(H)\Delta(G), \chi''_a(H)+\chi'(G)\Delta(H)\}$.
\end{Theorem}
\begin{proof}
    The proof of the Theorem \ref{avdskew} can be extended by considering $f$ to be a $\chi''_a(H)$-AVD-total coloring of $H$ and employing the matchings $A_1,A_2,\ldots,A_{\chi'(G)}$ of $E(G)$ and $B_1^{(i,k)},B_2^{(i,k)},\ldots\\,B_{\Delta(H)}^{(i,k)}$ of $E(H^{(i,k)})$. \qedhere

\end{proof}
\begin{Theorem}
    For graphs $G$ and $H$, $\chi''(G\mathbb{\triangle}(H)\le \min\{\chi''(H)+\chi'(H)\Delta(G), \chi''(H)+\chi'(G)\Delta(H)\}$.
\end{Theorem}

All the above results that are true for $G\mathbb{\triangle} H$ also hold for $H\nabla G$, with $\mathbb{\triangle}$ replaced by $\nabla$, $G$ replaced by $H$, and $H$ replaced by $G$.

\section{Conclusion}
We studied total and AVD-total colorings of the direct product $G\times H$ by varying several conditions on $G$ and $H$. We showed that, if at least one of the graphs $G$ or $H$ is $\Delta$-edge chromatic and satisfies the total coloring conjecture \ref{c1} (respectively, the AVD-total coloring conjecture \ref{c2}, then their direct product $G\times H$ also satisfies the corresponding conjecture. When both factors are $(\Delta+1)$-edge chromatic, we determined $\chi''_a(C_m \times H)$ , for any $r$-regular graph $H$, $r\le m+1$ and showed that $K_r \times K_s$ satisfies the AVD-Total Coloring Conjecture \ref{c2} for distinct odd primes $r\ge 5$ and $s\ge 5$. Using an approach similar to that for the direct product, we also established analogous results and general upper bounds on $\chi''_a(G \mathbb{\triangle} H)$ and hence hence on, $H \nabla G $. It remains open whether the Total Coloring Conjecture \ref{c1} and the AVD-Total Coloring Conjecture  \ref{c2} hold for $G \times H$ in general when both factors are $(\Delta+1)$-edge chromatic. Moreover, the exact value of $\chi''_a(K_m \times K_n)$ is still unknown for odd integers $m$ and $n$.

 \bibliographystyle{apalike}
 \bibliography{1}

\newpage

\end{document}